\documentclass[12pt,reqno]{amsart}
\usepackage{amsfonts,amssymb,latexsym,amsmath,amsthm,color}
\usepackage{listings}
\usepackage{textcomp}
\usepackage{bm}
\usepackage{diagbox} 
\usepackage{enumerate,enumitem,cite}
\usepackage{fullpage}
\usepackage{multirow}
\usepackage{makecell,array}
\usepackage{tablefootnote}

\usepackage{tabularx}
\usepackage{graphicx, amsmath, amssymb, amsthm,anysize,float,booktabs,geometry}
\usepackage{pdflscape}
\usepackage{caption} 

\usepackage{hyperref}

\hypersetup{citecolor=red, linkcolor=blue, colorlinks=true}

\marginsize{2.54cm}{2.54cm}{2.54cm}{2.54cm}
\allowdisplaybreaks

\newcommand{\Q}{\mathbb{Q}}

\newcommand{\mc}{\mathcal}

\newcommand{\PG}{\mathrm{PG}}

\theoremstyle{plain}
\newtheorem{theorem}{Theorem}[section]

\newtheorem{lemma}[theorem]{Lemma}

\newtheorem{proposition}[theorem]{Proposition}

\newtheorem{result}[theorem]{Result}

\theoremstyle{definition}

\numberwithin{equation}{section}

\def\<{\langle}
\def\>{\rangle}

\title{A quadratic lower bound for the parameters of Cameron-Liebler line classes}
\author{Qing Xiang, Haode Yan, Hanlin Zou}

\address{Qing Xiang, Department of Mathematics and Shenzhen International Center for Mathematics,
Southern University of Science and Technology, Shenzhen 518055, China}
\email{xiangq@sustech.edu.cn}

\address{Haode Yan, School of Science, Harbin Institute of Technology, Shenzhen 518055, China}
\email{yanhd@hit.edu.cn}

\address{Hanlin Zou, School of Mathematics and Statistics, Yunnan University, Kunming 650091, China}
\email{zouhanlin@ynu.edu.cn}

\date{}
\begin{document}
\maketitle

\begin{abstract}
Let $q$ be a prime power. We prove that every nontrivial Cameron-Liebler line class in $\PG(3,q)$ with parameter $x$ satisfies $x>\frac{19}{100}(q+1)^2$. This improves Metsch's general lower bound of order $q^{4/3}$ to a quadratic bound, and confirms his prediction from 2014.
\end{abstract}

\section{Introduction}\label{sec:intro}

Let $q$ be a prime power. A \emph{spread} of $\PG(3,q)$ is a set
of lines that partitions its point set. A set $\mc{L}$ of lines of $\PG(3,q)$ is called a \emph{Cameron-Liebler line class with parameter $x$} if every spread contains exactly $x$ lines of $\mc{L}$. Cameron and Liebler \cite{CL1982} introduced these classes in their study of collineation groups of projective spaces having equally many orbits on points and lines. Several equivalent characterizations of Cameron-Liebler line classes are given in \cite{Penttila1991}. Under the Klein correspondence, a Cameron-Liebler line class is precisely an $x$-tight sets of the hyperbolic quadric $Q^+(5,q)$ \cite{BKLP2007}. For their connection with Boolean degree one functions on Grassmann graphs and other objects, we refer the reader to \cite{FI2019,Ihringer2025}.

The empty set has parameter $0$. The set of all lines through a
point $P$ of $\PG(3,q)$ and the set of all lines in a plane $\pi$ of $\PG(3,q)$ both have parameter $1$. If the point $P$ lies outside the plane $\pi$, the union of these two sets is a Cameron-Liebler line class 
with parameter $2$. These examples and their complements are called
\emph{trivial}. It is known that every Cameron-Liebler line class
with parameter $x\leq2$ is trivial \cite{CL1982,Penttila1991}.

A central problem is to determine, for each prime power $q$, the
possible parameters of nontrivial Cameron-Liebler line classes
in $\PG(3,q)$. Since every spread consists of $q^2+1$ lines,
the complement of a class with parameter $x$ has parameter
$q^2+1-x$. Thus any lower bound on the parameter of a nontrivial
class yields a corresponding upper bound.

Early lower bounds on $x$ were obtained by Bruen and Drudge
\cite{BD1998}, Govaerts and Storme \cite{GS2004}, and De Beule,
Hallez and Storme \cite{DHS2008}. Metsch \cite{Metsch2010}
proved that there are no Cameron-Liebler line classes with
parameter $2<x\leq q$. He subsequently proved that every Cameron-Liebler line
class with parameter $x>2$ satisfies
\[
 x>q\sqrt[3]{\frac{q}{2}}-\frac{2q}{3},
\]
giving a lower bound of order $q^{4/3}$
\cite{Metsch2014}. In the same paper, Metsch suggested
that there might exist an absolute constant $c>0$ such
that no Cameron-Liebler line class has parameter
$2<x<cq^2$.
Feng, Momihara and Xiang \cite[Section 1]{FMX2015}
suggested that, for any fixed $c>0$ and
$0<\varepsilon<1$, there should be no Cameron-Liebler
line classes with parameter $2<x<cq^{2-\varepsilon}$
for all sufficiently large $q$.

In this paper, we obtain the following quadratic lower bound.

\begin{theorem}\label{thm:lower}
Let $\mc{L}$ be a Cameron-Liebler line class in $\PG(3,q)$
with parameter $x>2$. Then
\[
 x>\frac{19}{100}(q+1)^2.
\]
\end{theorem}

Theorem \ref{thm:lower} confirms the prediction of
Metsch with an explicit constant and, in particular,
settles the prediction of Feng, Momihara and Xiang
in a stronger form. Applying
Theorem \ref{thm:lower} to a nontrivial Cameron-Liebler line
class and its complement, we obtain
\[
 \frac{19}{100}(q+1)^2<x<q^2+1-\frac{19}{100}(q+1)^2.
\]
In particular, the smallest nontrivial parameter has order
$q^2$ as $q$ tends to infinity through the prime powers for
which nontrivial classes exist.

Another restriction on the possible parameters comes from
the modular equality of Gavrilyuk and Metsch \cite{GMetsch2014}.
They proved that if $m$ is the number of lines of $\mc{L}$
through a point or contained in a plane, then
\[
 \binom{x}{2}+m(m-x)\equiv0\pmod{q+1}.
\]
In particular, a necessary condition for the existence of a
Cameron-Liebler line class with parameter $x$ is that this
congruence has an integer solution in $m$.

The classification of Cameron-Liebler line classes is complete
for $q\leq5$. There are no nontrivial classes for $q=2$.
Up to complementation, the only nontrivial Cameron-Liebler line class has parameter $5$
for $q=3$ \cite{Drudge1998,Drudge1999} and $7$ for $q=4$
\cite{GP2005,GMog2014}. For $q=5$, Gavrilyuk and Metsch
\cite{GMetsch2014} determined the possible nontrivial parameters
to be $10,12,13$, up to complementation. Gavrilyuk and Matkin
\cite{GMatkin2018} subsequently completed the classification
of the line classes with these parameters.

Several infinite families of nontrivial Cameron-Liebler line classes are known. Bruen and Drudge \cite{BD1999} constructed a family with parameter $\frac{q^2+1}{2}$ for every odd $q$, generalizing an example of Drudge \cite{Drudge1999} in $\PG(3,3)$. Further constructions with the same parameter can be found in \cite{CP2017,CP2019a,CP2019b,GMP2018}.
Rodgers \cite{Rodgers2013} obtained computational examples with parameter $\frac{q^2-1}{2}$ for many odd values of $q$ satisfying
$q\equiv5$ or $9\pmod{12}$. Subsequently, De Beule, Demeyer, Metsch and Rodgers \cite{DDMR2016}, and independently Feng, Momihara and Xiang \cite{FMX2015}, established infinite families with this parameter.
Recently, we constructed Cameron-Liebler line classes with parameter $\frac{(q-2)(q+1)}{2}$ for $q=2^h$ with $h>1$ odd, and with parameter $\frac{(q-3)(q+1)}{2}$ for all prime powers $q>3$ satisfying $q\equiv3$ or $11\pmod{12}$ \cite{XYZ2026}. These families also include the parameter pairs $(q,x)=(27,336)$ and $(32,495)$, which were previously obtained by Rodgers \cite[Section 4.3]{Rodgers2012}.

In each of the above infinite families, $\frac{x}{q^2}$ tends to $\frac{1}{2}$ as $q$ tends to infinity. A smaller leading coefficient is attained by the construction of Feng, Momihara, Rodgers, Xiang and Zou \cite{FMRXZ2021}, who obtained Cameron-Liebler line classes with parameter $\frac{(q+1)^2}{3}$ for every prime power $q>2$ satisfying
$q\equiv2\pmod3$. This construction also gives the first infinite family of nontrivial Cameron-Liebler line classes for even $q$.

%

We briefly outline the proof of Theorem~\ref{thm:lower}. Suppose that $\mc{L}$ is a counterexample with minimum parameter for a fixed $q$. Let $b$ be the maximum number of lines of $\mc{L}$ through a point or in a plane. By duality, we may assume that a plane $\pi_0$ contains $b$ lines of $\mc{L}$.
Let $\mc{H}$ be the set of points $P$ in $\pi_0$ such that all $q+1$ lines of $\pi_0$ through $P$ belong to $\mc{L}$. We count in two ways the number $N$ of incident point-plane pairs $(P,\pi)$ such that $P\in\mc{H}$, $\pi\neq\pi_0$, and $\pi$ contains exactly $b$ lines of $\mc{L}$.
We first count these pairs by points and show that $|\mc{H}|>\frac{2b}{q+1}$. Applying the same argument dually, we find that for each $P\in\mc{H}$, there are at least $q+1$ choices for $\pi$. Consequently,
$N\geq(q+1)|\mc{H}|>2b$.
We next count these pairs according to the intersection line 
$\ell=\pi\cap\pi_0$. Since $\ell$ is a line of $\pi_0$ through a point of 
$\mc{H}$, it belongs to $\mc{L}$. We show that at most two such pairs give rise to the same line. Since $\pi_0$ contains exactly $b$ lines of $\mc{L}$, we have $N\leq 2b$, a contradiction.

\section{Preliminaries}\label{sec:prelim}

Throughout the paper, put
\[
 n=q+1,\qquad  \theta=q^2+q+1.
\]
There are $n(q^2+1)$ points, $n(q^2+1)$ planes and $(q^2+1)\theta$ lines.
Write $\mc{P}$ and $\mc{G}$ for the point set and line set, respectively.
Each line has $n$ points and lies in $n$ planes. A point-star and a plane
line set each contain $\theta$ lines.

Fix a Cameron-Liebler line class $\mc{L}$ with parameter $x$. We call a line
\emph{selected} if it belongs to $\mc{L}$, and \emph{unselected} otherwise.
For a point $P$ and a plane $\pi$, define their \emph{degree} by
\[
 d_P=|\{\ell\in\mc{L}: P\in\ell\}|,\qquad
 m_\pi=|\{\ell\in\mc{L}:\ell\subseteq\pi\}|.
\]
A point or plane is called \emph{full} if its degree is $\theta$. Thus a
full point means that $\mc{L}$ contains its whole point-star, and a full
plane means that $\mc{L}$ contains all lines in that plane.

For an incident point--plane pair $(P,\pi)$, the \emph{pencil} at $(P,\pi)$
is the set of the $n$ lines through $P$ in $\pi$. Write
\[
 \kappa(P,\pi)=|\{\ell\in\mc{L}\mid P\in\ell\subseteq\pi\}|.
\]
The pencil is \emph{full} if $\kappa(P,\pi)=n$. A full pencil need not be
contained in a full point-star or a full plane line set.

\noindent\textit{Duality.}
Projective duality interchanges points and planes and maps lines to lines,
preserving incidence with the roles reversed. In particular, the pencil
at \((P,\pi)\) corresponds to the pencil at \((\pi^*,P^*)\).
A spread consists of \(q^2+1\) pairwise skew lines; their duals are again
\(q^2+1\) pairwise skew lines and hence form a spread. Thus the dual
\(\mc{L}^*\) is a Cameron-Liebler line class with the same parameter \(x\).
Point and plane degrees are interchanged, and full objects and full
pencils correspond. We use the point and plane versions of the
identities below without repeating their proofs.

We will need the following standard identities for point and plane degrees.
Equations \eqref{eq:line-sums} and \eqref{eq:variance}
follow from the pattern identities of Gavrilyuk and
Mogilnykh \cite{GMog2014}, as stated in
\cite[Results 2.1 and 2.2]{GMatkin2018}.
Equation \eqref{eq:pencil} is the pencil characterization; see \cite[Theorem 1]{Penttila1991}.

\begin{result}\label{res:patterns}
One has $|\mc{L}|=x\theta$. For a line $\ell$, put
$e={\bf 1}_{\mc{L}}(\ell)$. Then
\begin{align}
 \sum_{P\in\ell}d_P=\sum_{\pi\supseteq\ell}m_\pi
 &=n(x+qe),\label{eq:line-sums}\\
 \sum_{P\in\ell}(d_P-x)^2+
 \sum_{\pi\supseteq\ell}(m_\pi-x)^2
 &=\begin{cases}
 nqx,&e=0,\\
 nq(n^2-x),&e=1.
 \end{cases}\label{eq:variance}
\end{align}
For every incident point--plane pair $(P,\pi)$,
\begin{equation}\label{eq:pencil}
 d_P+m_\pi=x+n\kappa(P,\pi).
\end{equation}
\end{result}

\section{The quadratic lower bound}\label{sec:lower}

\subsection{Degree bounds}
We first bound the degrees of points and planes that are not full.

\begin{lemma}\label{lem:deg}
Let $\mc{L}$ be a Cameron-Liebler line class of $\PG(3,q)$ with parameter $x$. 
For a point $P$ with $d_P<\theta$, we have $|d_P-x|\leq q\sqrt{x}$. Dually, for a plane $\pi$ with $m_\pi<\theta$, we have $|m_\pi-x|\leq q\sqrt{x}$.
\end{lemma}
\begin{proof}
Since $d_P<\theta$, there exists a line $\ell\notin\mc{L}$ through $P$. By \eqref{eq:line-sums}, we have 
\[\sum_{Q\in \ell, Q\neq P}(d_Q-x)=-(d_P-x).\]
By Cauchy-Schwarz, we have
\[\sum_{Q\in \ell}(d_Q-x)^2\geq (d_P-x)^2+\frac{(d_P-x)^2}{q}=\frac{n(d_P-x)^2}{q}.\]
On the other hand, we deduce from \eqref{eq:variance} that 
\[\sum_{Q\in \ell}(d_Q-x)^2\leq nqx.\]
Therefore, we have $(d_P-x)^2\leq q^2x$, which proves the first statement. The second statement follows by duality.
\end{proof}

The next proposition gives a lower bound for the maximum degree.

\begin{proposition}\label{prop:moment}
Let $\mc{L}$ be a Cameron-Liebler line class in $\PG(3,q)$ with parameter $x>0$.
If all point and plane degrees are at most $M$, then
\begin{equation}\label{eq:moment-bound}
 M\geq\frac{\theta(n^2-x)}{2(\theta-x)}
 =\frac{n^2}{2}+\frac{qx}{2(\theta-x)}
 >\frac{n^2}{2}.
\end{equation}
\end{proposition}
\begin{proof}
Let $\mc{D}$ be the multiset of all point and plane degrees, and let
$F_\ell$ denote the left-hand side of \eqref{eq:variance}.
Each point is on $\theta$ lines and each plane contains $\theta$ lines;
in either case, its degree counts the selected ones.
Summing \eqref{eq:variance} over all lines and over
the selected lines, respectively, gives
\begin{align*}
 \theta\sum_{z\in\mc{D}}(z-x)^2
 &=\sum_{\ell\in\mc{G}}F_\ell
 =2\theta nqx(\theta-x),\\
 \sum_{z\in\mc{D}}z(z-x)^2
 &=\sum_{\ell\in\mc{L}}F_\ell
 =\theta nqx(n^2-x).
\end{align*}
Since $0<x\leq q^2+1<\theta$ and $z\leq M$ for every $z\in \mc{D}$, we obtain
\[
 M\geq
 \frac{\sum_{z\in\mc{D}}z(z-x)^2}{\sum_{z\in\mc{D}}(z-x)^2}
 =\frac{\theta(n^2-x)}{2(\theta-x)}=\frac{n^2}{2}+\frac{qx}{2(\theta-x)}
 >\frac{n^2}{2}.\qedhere
\]
\end{proof}

Combining Lemma~\ref{lem:deg} and Proposition~\ref{prop:moment}, we see that, if $\mc{L}$ has no full point or plane and $x>0$, then its maximum point or plane degree $M$ satisfies
\begin{equation}\label{eq:degree-range}
 \frac{n^2}{2}+\frac{qx}{2(\theta-x)}\leq M\leq x+q\sqrt{x}.
\end{equation}

The next result shows that \eqref{eq:degree-range} applies to all Cameron-Liebler line classes with minimum nontrivial parameter.

\begin{lemma}\label{lem:minipara}
Suppose that a nontrivial Cameron-Liebler line class exists in
$\PG(3,q)$, and let $x_0$ be the smallest parameter of such classes.
Then every line class with parameter $x_0$ has no full point or full plane.
\end{lemma}

\begin{proof}
For $q=2$, all Cameron-Liebler line classes are trivial. 
Thus $q\geq3$, and Metsch's theorem \cite{Metsch2010} gives $x_0>q$.

Suppose that a class with parameter $x_0$ contains a full point or
a full plane. Delete all lines through that point or in that plane.
Since every spread contains exactly one deleted line, the remaining
set is a Cameron-Liebler line class with parameter $x_0-1$.
As $x_0$ is nontrivial, we have
\[
 3\leq q\leq x_0-1<x_0<q^2-1.
\]
Thus the remaining class is nontrivial, contradicting the
minimality of $x_0$.
\end{proof}

\subsection{The quadratic lower bound}\label{subsec:lower}

Suppose that a counterexample to Theorem \ref{thm:lower}
exists. Fix such a prime power $q$ and choose a
counterexample $\mc{L}$ with minimum parameter $x$.
Then
\[
 2<x\leq\frac{19}{100}(q+1)^2.
\]
In particular, $q\geq3$ and $x<q^2-1$.
Thus $x$ is the smallest nontrivial parameter.
By Lemma \ref{lem:minipara}, $\mc{L}$ has no full
point or full plane.
After dualizing, choose a plane $\pi_0$ attaining the maximum of all
point and plane degrees. Put
\[
 b=m_{\pi_0},\qquad
 \mc{H}=\{P\in\pi_0:\kappa(P,\pi_0)=n\},\qquad H=|\mc{H}|,
\]
and write
\[
 C=\frac{x}{n^2},\qquad \beta=\frac{b}{n^2},\qquad
 t=\frac{q}{n}.
\]
The degree bounds in Lemma \ref{lem:deg} and Proposition \ref{prop:moment} give
\begin{equation}\label{eq:bcbounds1}
 0<C\leq\frac{19}{100},\qquad
 \frac{1}{2}<\beta\leq C+t\sqrt C<C+\sqrt C<\frac{63}{100}.
\end{equation}

The following count will be used at $\pi_0$ and, dually, at points of
$\mc{H}$.

\begin{lemma}\label{lem:J}
Let $\pi$ be a plane of degree $m=zn^2$, where
$\frac{1}{2}\leq z<1$, and let
$J=|\{P\in\pi:\kappa(P,\pi)=n\}|$.
Then $(1-z)^2>C-(z-C)^2>0$, and
\begin{equation}\label{eq:uniform-local}
 \frac{J}{n}>L(z,C):=
 \frac{z}{1-z}
 -\frac{C-(z-C)^2}{(1-z)(1-z-\sqrt{C-(z-C)^2})}.
\end{equation}
Moreover,
\begin{equation}\label{eq:pencil-counts}
 J\leq\frac{qm}{n^2-m},
 \qquad
 J^2-(4q+5)J+6m\geq0.
\end{equation}
The dual statement also holds.
For real numbers $z$ and $C$ satisfying
$\frac12\leq z<1$, $0<C\leq\frac{19}{100}$ and
$C>(z-C)^2$, the function $L$ satisfies
\begin{equation}\label{eq:L-monotonicity}
 \frac{\partial L}{\partial z}(z,C)>\frac{1}{(1-z)^2},
 \qquad
 \frac{\partial L}{\partial C}(z,C)<0.
\end{equation}
\end{lemma}

\begin{proof}
For $P\in\pi$, put
\[
 \kappa_P=\kappa(P,\pi),\qquad
 v_P=\frac{d_P-x}{n^2}=\frac{\kappa_P}{n}-z,
\]
where the second equality follows from \eqref{eq:pencil}.
Counting incident point-line pairs and ordered triples
$(P,\ell_1,\ell_2)$, where $\ell_1\neq\ell_2$ are selected lines
in $\pi$ and $P\in\ell_1\cap\ell_2$, gives
\[
 \sum_{P\in\pi}\kappa_P=mn,\qquad
 \sum_{P\in\pi}\kappa_P(\kappa_P-1)=m(m-1).
\]
Since $m=zn^2$ and $n^2-\theta=q$, it follows that
\begin{equation}\label{eq:sumvp2}
 \sum_{P\in\pi}v_P^2
 =\frac{m(m-1)+mn}{n^2}-2zm+\theta z^2
 =qz(1-z).
\end{equation}
Each of the $J$ points with $\kappa_P=n$ contributes $(1-z)^2$
to this sum. Hence
$J(1-z)^2\leq qz(1-z)$, proving the first inequality
in \eqref{eq:pencil-counts}.

For a selected line $\ell\subseteq\pi$, put
$j_\ell=|\{P\in\ell:\kappa_P=n\}|$.
Every line of $\pi$ through a point with $\kappa_P=n$
is selected, so
\[
 \sum_{\substack{\ell\subseteq\pi\\\ell\in\mc{L}}}j_\ell=nJ,
 \qquad
 \sum_{\substack{\ell\subseteq\pi\\\ell\in\mc{L}}}
 j_\ell(j_\ell-1)=J(J-1).
\]
Since $j_\ell$ is an integer, we have
\[
 0\leq
 \sum_{\substack{\ell\subseteq\pi\\\ell\in\mc{L}}}
 (j_\ell-2)(j_\ell-3)
 =J^2-(4q+5)J+6m,
\]
proving the second inequality in \eqref{eq:pencil-counts}.

We now prove \eqref{eq:uniform-local}. Put
\[
 \rho=\sqrt{t^2C-(z-C)^2},
 \qquad r=\sqrt{C-(z-C)^2}.
\]
Lemma \ref{lem:deg} gives $(z-C)^2\leq t^2C<C$,
so $0\leq\rho<r$. Also, since $C\leq\frac{19}{100}$,
\[
 (1-z)^2-r^2
 =2\left(z-\frac{1+C}{2}\right)^2
  +\frac{C^2-4C+1}{2}>0.
\]
Thus $0\leq\rho<r<1-z$, proving $(1-z)^2>C-(z-C)^2>0$.

Let $\ell\subseteq\pi$ be an unselected line and let $P\in\ell$.
By \eqref{eq:line-sums}, we have
\[
 \sum_{\substack{Q\in\ell\\Q\neq P}}v_Q=-v_P,
 \qquad
 \sum_{\substack{\sigma\supseteq\ell\\\sigma\neq\pi}}
 (m_\sigma-x)=-(m-x).
\]
Applying Cauchy-Schwarz to these
two sums and using \eqref{eq:variance}, we obtain

\begin{equation}\label{eq:vp2rho2}
 \frac{v_P^2}{t}
 \leq\sum_{Q\in\ell}v_Q^2=\frac{nqx}{n^4}-\sum_{\sigma\supseteq\ell}\frac{(m_\sigma-x)^2}{n^4}
 \leq tC-\frac{(m-x)^2}{tn^4}
 =\frac{\rho^2}{t}.
\end{equation}
Consequently, $|v_P|\leq\rho$ whenever $\kappa_P<n$.
The $J$ points with $\kappa_P=n$ have $v_P=1-z$,
and each point $P\in\pi$ lies on $n-\kappa_P=n(1-z-v_P)$
unselected lines in $\pi$. Hence \eqref{eq:vp2rho2} and \eqref{eq:sumvp2} yield
\[
(1-z-\rho)(qz(1-z)-J(1-z)^2)\leq
 \sum_{P\in\pi}(1-z-v_P)v_P^2=
 \frac{1}{n}
 \sum_{\substack{\ell\subseteq\pi\\\ell\notin\mc{L}}}
 \sum_{P\in\ell}v_P^2
 \leq\frac{\theta-m}{q}\rho^2.
\]
Using $\frac{\theta}{n^2}=1-t(1-t)$ and rearranging, we obtain
\[
 \frac{J}{n}\geq
 \frac{tz}{1-z}
 -\frac{1-z-t(1-t)}{t(1-z)^2}
  \frac{\rho^2}{1-z-\rho}.
\]

To obtain a bound independent of $t$, note that
$1-z\leq\frac{1}{2}<t$ implies
$\frac{1-z-t(1-t)}{t}\leq1-z$. Moreover,
\[
 \frac{r^2}{1-z-r}-\frac{\rho^2}{1-z-\rho}
 \geq\frac{r^2-\rho^2}{1-z-r}
 \geq\frac{(1-t^2)C}{1-z}.
\]
It follows that
\[
 \frac{J}{n}\geq L(z,C)
 +\frac{1-t}{(1-z)^2}
  \bigl((1+t)C-z(1-z)\bigr).
\]
Lemma \ref{lem:deg} and $\sqrt{C}\leq C+\frac{1}{4}$ give
$z\leq C+t\sqrt{C}\leq(1+t)C+\frac{t}{4}$.
Therefore
\[
 (1+t)C-z(1-z)
 \geq z^2-\frac{t}{4}
 \geq\frac{1-t}{4}>0.
\]
This proves \eqref{eq:uniform-local}.

It remains to prove \eqref{eq:L-monotonicity}.
Put $u=\frac{r}{1-z}$. Then $0<u<1$ and
\[
 L(z,C)=\frac{z}{1-z}-\frac{u^2}{1-u}.
\]
Note that
\[
 \frac{\partial u}{\partial z}
 =\frac{C-(z-C)(1-C)}{r(1-z)^2},
 \qquad
 \frac{\partial u}{\partial C}
 =\frac{1+2(z-C)}{2r(1-z)}.
\]
Since $z-C\geq\frac{31}{100}$ and $C-(z-C)(1-C)
 \leq\frac{19}{100}
 -\frac{31}{100}\cdot\frac{81}{100}<0$, 
we have $\frac{\partial u}{\partial z}<0$ and
$\frac{\partial u}{\partial C}>0$.
Therefore,
\[
 \begin{aligned}
 \frac{\partial L}{\partial z}(z,C)
 &=\frac{1}{(1-z)^2}
 -\frac{u(2-u)}{(1-u)^2}
  \frac{\partial u}{\partial z}
 >\frac{1}{(1-z)^2},\\
 \frac{\partial L}{\partial C}(z,C)
 &=-\frac{u(2-u)}{(1-u)^2}
   \frac{\partial u}{\partial C}<0.
 \end{aligned}
\]
This completes the proof.
\end{proof}

\begin{lemma}\label{lem:bcbounds2}
We have $C>3-2\sqrt{2}$ and $\frac{1+C}{2}\leq\beta<\frac{73}{120}$.
\end{lemma}

\begin{proof}
By Lemma \ref{lem:J}, we have $\frac{H}{n}>L(\beta,C)\geq L\left(\frac{1}{2},\frac{19}{100}\right)>0$. 
Thus $H>0$. Choose $P\in\mc{H}$. By \eqref{eq:pencil}, we have $d_P=x+n^2-b\leq b$. Thus 
\[\beta\geq \frac{1+C}{2}.\]
Together with Lemma \ref{lem:deg}, this gives $\frac{1-C}{2}\leq\beta-C
\leq t\sqrt{C}<\sqrt{C}$. We then deduce that $C>3-2\sqrt{2}$. 

Finally, we prove the upper bound $\beta<\frac{73}{120}$. 
By \eqref{eq:pencil-counts} and \eqref{eq:bcbounds1}, we have
$\frac{H}{n}\leq\frac{t\beta}{1-\beta}<2$ and
$\left(\frac{H}{n}-2\right)^2>4-6\beta$.
Together with Lemma \ref{lem:J}, this implies that
\begin{equation}\label{eq:lbcupper}
 L(\beta,C)<\frac{H}{n}<U(\beta):=2-\sqrt{4-6\beta}.
\end{equation}
Suppose that $\beta\geq B:=\frac{73}{120}$.
For $B\leq z\leq\beta<\frac{63}{100}$,
\eqref{eq:L-monotonicity} gives
\[
 \frac{\mathrm d}{\mathrm dz}
 \left(L\left(z,\frac{19}{100}\right)-U(z)\right)
 >\left(\frac{120}{47}\right)^2
  -\frac{3}{\sqrt{11/50}}>0.
\]
Since $L$ decreases with $C$, it follows that $L(\beta,C)-U(\beta)\geq L\left(B,\frac{19}{100}\right)-U(B)>0$. 
This contradicts \eqref{eq:lbcupper}, proving
$\beta<\frac{73}{120}$.
\end{proof}

\begin{lemma}\label{lem:nh2b}
We have $nH>2b$. 
\end{lemma}
\begin{proof}
It suffices to show $L(\beta,C)>2\beta$. For fixed $C$, 
by \eqref{eq:L-monotonicity}, the function $L(z,C)-2z$
is strictly increasing in $z$ for $z\geq\frac{1}{2}$. Thus 
\[L(\beta,C)-2\beta\geq L\left(\frac{1+C}{2},C\right)-1-C=:f(C).\]
Put $w=\frac{1-C}{2}$ and $r=\sqrt{C-w^2}$. Then
\[
 f(C)=\frac{1}{w}-2-C-\frac{r^2}{w(w-r)}.
\]
Since $\frac{\mathrm{d}}{\mathrm{d}C}r^2=1+w$ and
$w(w-r)$ is positive and strictly decreasing in $C$, we have
\[
 f'(C)<\frac{1}{2w^2}-1-\frac{1+w}{w(w-r)}<0.
\]
This shows that $f(C)$ is strictly decreasing
on $(3-2\sqrt{2},\frac{19}{100}]$. Hence
\[
L\left(\frac{1+C}{2},C\right)-1-C \geq L\left(\frac{119}{200},\frac{19}{100}\right)-\frac{119}{100}>0.\]
This completes the proof.
\end{proof}

\begin{lemma}\label{lem:Hpoints}
Every point of $\mc{H}$ lies in at
least $n+1$ planes of degree $b$.
\end{lemma}
\begin{proof}
Fix $P\in\mc{H}$, and let 
\[K(P)=|\{\sigma: P\in\sigma, \kappa(P,\sigma)=n\}|.\]
By \eqref{eq:pencil}, we have 
\begin{equation}\label{eq:hdp}
d_P=x+n^2-b,
\end{equation} 
and a plane $\sigma$ through $P$ has degree $b$ if and only if $\kappa(P,\sigma)=n$. Thus $K(P)$ is exactly the number of planes of degree $b$ through $P$. By Lemma \ref{lem:bcbounds2} and \eqref{eq:hdp}, we have $\frac{d_P}{n^2}=1+C-\beta>1+3-2\sqrt{2}-\frac{73}{120}>\frac{1}{2}$. Also, $1+C-\beta\leq\frac{1+C}{2}<1$.
Put $d=\beta-C$ and $s=\sqrt{C-(1-\beta)^2}$.
Applying the dual form of Lemma \ref{lem:J} at $P$
gives $0<s<d$ and
\begin{equation}\label{eq:Klower}
 \frac{K(P)}{n}-1
 >L(1+C-\beta,C)-1
 =\frac{(1-2d)(d-s)-s^2}{d(d-s)}.
\end{equation}

For fixed $C$, \eqref{eq:L-monotonicity} shows that
$L(1+C-\beta,C)$ is strictly decreasing in $\beta$.
For fixed $\beta$, direct differentiation gives
\[
 \frac{\partial}{\partial C}L(1+C-\beta,C)
 =-\frac{s\bigl(3d-2s+2s(2d-s)\bigr)}{2d^2(d-s)^2}<0,
\]
since $0<s<d$. Thus $L(1+C-\beta,C)$ is also strictly
decreasing in $C$. Consequently,
\[
L(1+C-\beta,C)-1\geq L\left(\frac{349}{600},\frac{19}{100}\right)-1
>0.
\]
Together with \eqref{eq:Klower}, this gives $K(P)>n$,
and hence $K(P)\geq n+1$.
\end{proof}

\begin{lemma}\label{lem:hkupper}
For a selected line $\ell\subseteq\pi_0$, let
\[
 h_\ell=|\ell\cap\mc{H}|,\qquad
 k_\ell=|\{\sigma:\ell\subseteq\sigma,\ m_\sigma=b\}|.
\]
Then $h_\ell(k_\ell-1)\leq2$.
\end{lemma}

\begin{proof}
By \eqref{eq:hdp}, we have $d_P-x=n^2-b$ for every
$P\in\mc{H}$. We deduce from \eqref{eq:variance} that
\begin{equation}\label{eq:hkupper}
 h_\ell(1-\beta)^2+k_\ell(\beta-C)^2
 \leq t(1-C)<1-C.
\end{equation}
Put
\[
 Z(\beta,C)=3(1-\beta)^2+2(\beta-C)^2-(1-C).
\]
The bounds in Lemma \ref{lem:bcbounds2} give $\frac{\partial Z}{\partial\beta}=10\beta-4C-6<0$ and $\frac{\partial Z}{\partial C}=1-4\beta+4C<0$. 
Hence
\[
 Z(\beta,C)\geq
 Z\left(\frac{73}{120},\frac{19}{100}\right)
 =\frac{77}{360000}>0.
\]
Suppose that $h_\ell(k_\ell-1)\geq3$. Since $h_\ell$ and $k_\ell$ are integers,
we have $k_\ell\geq2$ and $h_\ell+k_\ell\geq5$.
Also, $\beta\geq\frac{1+C}{2}$ gives
$\beta-C\geq1-\beta>0$. Therefore,
\begin{align*}
h_{\ell}(1-\beta)^2+k_\ell(\beta-C)^2
 &\geq(h_\ell+k_\ell-2)(1-\beta)^2+2(\beta-C)^2\\
 &\geq3(1-\beta)^2+2(\beta-C)^2\\
 &>1-C,
\end{align*}
which is contrary to \eqref{eq:hkupper}. This completes the proof.
\end{proof}

We are now ready to prove the quadratic lower bound. 

\begin{proof}[Proof of Theorem \ref{thm:lower}]
Let 
\[N=|\{(P,\pi): P\in\mc{H}, P\in \pi\neq \pi_0, m_\pi=b\}|.\]
By Lemma \ref{lem:Hpoints}, each point $P\in \mc{H}$ lies in at least $n+1$ planes of degree $b$, including $\pi_0$. Together with Lemma \ref{lem:nh2b}, we deduce that 
\[N\geq nH>2b.\] 
For each such pair $(P,\pi)$, the line
$\ell=\pi\cap\pi_0$ belongs to $\mc{L}$ since
$P\in\mc{H}$. Conversely, each selected line
$\ell\subseteq\pi_0$ accounts for exactly
$h_\ell(k_\ell-1)$ such pairs. By Lemma \ref{lem:hkupper}, we have
\[N=\sum_{\ell\subseteq \pi_0, \ell\in \mc{L}}h_\ell(k_\ell-1)\leq 2b,\]
a contradiction. This completes the proof.
\end{proof}

\section*{Acknowledgement} 

This research was supported by the National Key Research and Development
Program of China (Grant No. 2025YFA1017700). Qing Xiang was
supported in part by the National Natural Science Foundation of China (Grant No.12131011). Haode Yan was supported in part by the National Natural Science Foundation
of China (Grant No. 12471494) and the National Cryptologic Science
Fund of China (Grant No. 2025NCSF02045).
Hanlin Zou was supported in part by the National Natural Science Foundation of China (grant No. 12461061), and the Yunnan Fundamental Research Projects (grant No. 202601AT070176).

\section*{Declaration on the use of generative AI}
The authors used ChatGPT, under their guidance, to develop and
simplify mathematical arguments, assist in drafting and proofreading the
manuscript, and improve the English writing. The authors take full responsibility for the correctness of all proofs and for any remaining errors in the manuscript.

\end{document}